\documentclass[11pt,a4paper]{article}
\usepackage[margin=29mm]{geometry}
\usepackage{amsmath,amssymb,amsthm,mathtools,tikz,hyperref,ragged2e}
\usetikzlibrary{arrows.meta}
\newtheorem{theorem}{Theorem}
\newtheorem{proposition}[theorem]{Proposition}
\newtheorem{definition}[theorem]{Definition}
\newtheorem{lemma}[theorem]{Lemma}
\newtheorem{corollary}[theorem]{Corollary}
\theoremstyle{remark}\newtheorem{remark}[theorem]{Remark}

\title{A Local Obstruction to Shadowing in Planar Billiards with Flat Boundary Segments}
\author{Eduardo A. Canale\\\small IMERL, Facultad de Ingenier\'ia, Universidad de la Rep\'ublica, Uruguay}
\date{December 2026 -- working manuscript (v13)}

\begin{document}
\maketitle
\begin{abstract}
We show that a planar billiard map fails the shadowing property whenever it admits a regular periodic orbit whose collisions all occur on locally straight boundary segments. Unfolding two traversals of the periodic orbit gives an exact local shear in oriented-line coordinates. An elementary abstract obstruction applies: arbitrarily small changes of direction generate periodic pseudo-orbits whose transverse displacement oscillates, whereas exact orbits following the same itinerary have monotone transverse displacement at return times. The obstruction already appears over one pseudo-period. For every sufficiently small error $\delta>0$, an open set of initial conditions of collision measure at least $c\sqrt\delta$ admits such pseudo-orbits. We prove a matching upper bound for infinite pseudo-orbits confined to the local itinerary, together with a finite-time version and sharp asymptotics for maximal confinement times. On a subset of comparable measure the obstruction is visible in $O(\delta^{-1/2})$ collisions. Applications include Bunimovich and elliptical stadiums, mushroom billiards and polygonal billiards admitting a regular periodic orbit. The obstruction extends to billiards in any dimension, where the return map near such an orbit is a shear twisted by a rotation.
\end{abstract}
\section{Introduction}
The shadowing property concerns the possibility of tracing approximate trajectories by exact ones, uniformly in time; see \cite{pilyugin}. In billiards, singularities and nonuniform hyperbolicity complicate this relation. Here we isolate a different mechanism, entirely in a regular part of phase space, arising from the geometry of a periodic trajectory reflecting exclusively on flat pieces of the boundary.

Failure of shadowing is easy to see for maps with conserved quantities. For the circular billiard, whose collision map in normalized coordinates is $T(s,\varphi)=(s+\omega(\varphi)\bmod 1,\varphi)$, the angle $\varphi$ with the inward normal is conserved. Its invariant circles realize rational and irrational rotations. A pseudo-orbit changing $\varphi$ in arbitrarily small increments between two distinct interior levels cannot be followed by any exact orbit.

Ergodicity does not help either. An irrational rotation $R_\alpha$ of $\mathbb R/\mathbb Z$ is ergodic but fails shadowing. Fix $0<\varepsilon<1/2$. For any $x$ and $\delta>0$, choose $N\ge1$ with $d(R_\alpha^N x,x)<\delta$. The sequence $x_{kN+r}=R_\alpha^r x$ ($0\le r<N$) is periodic, with a single closing error per period. If an orbit of $y$ shadows it, then $d(R_\alpha^{kN}y,x)<\varepsilon$ for every $k\ge0$. Since $N\alpha$ is irrational, these sampled points are dense, a contradiction. Unlike the argument below, this proof uses recurrence and density rather than a local reversal of transverse drift.

The stadium of Bunimovich \cite{bunimovich} is ergodic and has strongly chaotic global dynamics. Nevertheless it fails shadowing for a local reason. The simplest instance is the family of perpendicular bouncing-ball orbits: an approximate orbit may drift slowly along the straight sides and then reverse its drift by a small change of direction, while an exact orbit following the same itinerary cannot reverse its drift. This family of parabolic, nonisolated periodic orbits also plays a central role in the polynomial decay of correlations of the stadium \cite{markarian}. The mechanism works even when successive reflecting sides are not parallel. The unfolding construction familiar from polygonal billiards \cite{masur} provides the appropriate coordinates.

\paragraph{Contributions and structure.} Proposition~\ref{abstract} isolates an elementary obstruction near a shear. We do not know a reference stating it in this form, but the argument is close in spirit to known obstructions for integrable twist maps and near invariant curves \cite{bessa}; the main contributions are the exact normal form of Lemma~\ref{shear}, its consequences for billiards, and the quantitative estimates of Section~\ref{quant}. Proposition~\ref{abstract} and Lemma~\ref{shear} together imply Theorem~\ref{main}. Section~\ref{quant} gives a lower bound of order $\sqrt\delta$ for the measure of bad initial conditions and a matching local upper bound, without ergodicity, mixing or hyperbolicity. The upper bound also yields a trade-off between the error and the number of complete returns, an upper bound on the confinement time, and an asymptotically sharp comparison with exact maximal confinement times for the local return map. Section~\ref{apps} lists applications. Section~\ref{sec:higher-dim} extends the obstruction to higher dimensions, where the return map is a shear twisted by a rotation around the periodic orbit, possibly of infinite order.

\paragraph{Related work on shadowing.} General background may be found in \cite{pilyugin,sakai}. For diffeomorphisms of closed manifolds, pseudo-orbits staying sufficiently close to a hyperbolic set can be shadowed, and Lipschitz shadowing is equivalent to structural stability \cite{tikhomirov}. Nonhyperbolicity alone does not destroy shadowing: \cite[Chapter 2]{sakai} contains an interval homeomorphism with Lipschitz shadowing and a nonisolated fixed point. For geodesic flows on closed surfaces, invariant curves around an irrationally elliptic closed orbit obstruct shadowing, while an obstruction to robust shadowing at parabolic closed orbits is obtained by perturbing the metric to produce elliptic ones \cite{bessa}. These results do not apply directly to billiard maps with singularities. Here the obstruction is obtained for the given system, near parabolic orbits and without invariant curves. The periodic orbits considered here are parabolic: the derivative of the return at the periodic point is the Jordan block with diagonal entries 1 and upper-right entry $L$. We use the exact local shear, not parabolicity alone. Shadowing has also been studied for discontinuous one-dimensional maps \cite{bura}; our obstruction lies entirely in the regular region.
\section{Setting and definitions}
Let $Q$ be a bounded planar billiard table with piecewise smooth boundary consisting of finitely many regular pieces. A collision state $(q,v)$ consists of a point in the interior of a smooth boundary piece and a unit vector pointing strictly into $Q$ (outgoing velocity). Let $M$ be the space of these states and $T:D_T\to M$ the specular collision map, where $D_T\subset M$ consists of states with a regular transverse next collision. We use the metric
\[d((q,v),(q',v'))=|q-q'|+|v-v'|.\]
Let $M_\infty$ be the states with complete regular forward and backward orbits. The invariant collision measure $\mu$ has density proportional to $\cos\varphi\,ds\,d\varphi$ \cite{chernov}. A periodic orbit is regular if all collisions are transverse, in the interiors of smooth pieces, and no other contact with the boundary occurs. Every fixed finite range of iterates is smooth near such an orbit.
\begin{definition}
For $\delta,\varepsilon>0$, a finite or infinite sequence $(x_k)_{0\le k<K}$, $K\le\infty$, is a $\delta$-pseudo-orbit if $x_k\in D_T$ and $d(Tx_k,x_{k+1})<\delta$ whenever $k+1<K$. It is $\varepsilon$-shadowed if there exists $y\in M$ with $T^ky$ defined and $d(T^ky,x_k)<\varepsilon$ for every index. The map has shadowing if for each $\varepsilon>0$ there exists $\delta>0$ for which every infinite $\delta$-pseudo-orbit is $\varepsilon$-shadowed.
\end{definition}
Our pseudo-orbits are periodic and lie in a compact subset of the regular region. Thus the obstruction applies to one-sided and two-sided shadowing, as well as to pseudo-orbits confined to a compact neighborhood containing the construction (not to arbitrary compact subsets). If $M_\infty$ has full collision measure, the constructions can also be restricted to $M_\infty$, as detailed below.
\section{An abstract obstruction}
Write $R(\alpha,\beta)=[-\alpha,\alpha]\times[-\beta,\beta]$.
\begin{proposition}\label{abstract}
Let $(X,d)$ be a metric space and $T:D\to X$, $D\subset X$. Suppose there exist $m\ge1$, $a,b>0$, an open set $W\subset X$, a homeomorphism $\Psi:W\to V$ onto an open set $V\subset\mathbb R^2$ with $R(3a,2b)\subset V$, and a continuous odd function $f:[-2b,2b]\to\mathbb R$, positive on $(0,2b]$ and satisfying $|f|\le a$, such that $T^m$ is defined throughout $\Psi^{-1}(R(2a,2b))$ and
\begin{equation}\label{abs-shear}
\Psi T^m\Psi^{-1}(u,\theta)=(u+f(\theta),\theta).
\end{equation}
Then there exists $\varepsilon_0>0$ such that for every $\delta>0$ there is $\beta\in(0,b)$ for which every point of $U_\delta=\Psi^{-1}((-a/4,0)\times(0,\beta))$ starts a periodic $\delta$-pseudo-orbit not $\varepsilon_0$-shadowed even over one pseudo-period (including its closing state). In particular, $T$ does not have the shadowing property.
\end{proposition}
\begin{proof}
Put $F=T^m$, $K=\Psi^{-1}(R(a,b))$, and write $\Psi(y)=(u(y),\theta(y))$ for $y\in W$. By compactness and uniform continuity, choose $\varepsilon_0>0$ so that if $x\in K$ and $d(x,y)<\varepsilon_0$, then $y\in\Psi^{-1}(R(2a,2b))$ and
\begin{equation}\label{eq:close}|u(y)-u(x)|<a/8.\end{equation}
By uniform continuity of $\Psi^{-1}$ choose $\eta\in(0,b)$ such that for $|u|\le a$ and $0<\theta<\eta$,
\begin{equation}\label{eq:flip}d(\Psi^{-1}(u,\theta),\Psi^{-1}(u,-\theta))<\delta.\end{equation}
Choose $0<\beta<\eta$ with $f(\theta)<a/8$ for $0<\theta<\beta$. For $(u_0,\theta)\in(-a/4,0)\times(0,\beta)$ set $h=f(\theta)$ and $N=\lceil a/(2h)\rceil$, so $a/2\le Nh<5a/8$. Define $z_j=\Psi^{-1}(u_j,\theta_j)$ by
\[
(u_j,\theta_j)=\begin{cases}(u_0+jh,\theta),&0\le j<N,\\(u_0+(2N-j)h,-\theta),&N\le j<2N,\\(u_0,\theta),&j=2N.\end{cases}
\]
All $z_j$ belong to $K$. By oddness of $f$, the only errors under $F$ occur at $j=N-1,2N-1$, where the angles change sign and \eqref{eq:flip} applies. Set $x_{jm+r}=T^rz_j$ for $0\le j<2N$, $0\le r<m$, and extend periodically. All intermediate iterates are defined; the errors at block boundaries are exactly those for $F$.

If $y$ shadows this sequence up to time $2Nm$, let $y_j=T^{jm}y$. Each $y_j$ is in the larger rectangle by \eqref{eq:close}. Formula \eqref{abs-shear} implies that the angle is constant and $u(y_j)$ is monotone. But both $u(y_N)-u(y_0)$ and $u(y_N)-u(y_{2N})$ exceed $Nh-a/4>0$, a contradiction.
\end{proof}
\section{The billiard normal form}
\begin{lemma}\label{shear}
Let $z$ be the periodic state of a regular periodic orbit of period $p$ whose collisions lie in locally straight boundary segments, put $m=2p$, and let $L>0$ be the length of the reference periodic trajectory over $m$ collisions. There is a smooth local chart $\Psi$ near $z$, with $\Psi(z)=(0,0)$, in which the local branch of $T^m$ has the form
\begin{equation}\label{eq:shear}
(u,\theta)\longmapsto (u+L\tan\theta,\theta).
\end{equation}
The formula holds whenever the initial state is in a sufficiently small neighborhood, with the image expressed in the same chart (possibly on a larger neighborhood).
\end{lemma}
\begin{proof}
Unfold the prescribed sequence of $m$ collisions by reflecting the successive copies of the table in the supporting lines of the sides encountered. Let $g$ be the isometry taking the original table to the final copy. The unfolded reference trajectory is a straight segment of length $L$ in the initial outgoing direction $e$. Since the reference state returns to itself, $g(q)=q+Le$ and the linear part of $g$ fixes $e$. Because $m$ is even, that linear part is orientation preserving. An orientation-preserving orthogonal transformation of the plane fixing a unit vector is the identity. Thus $g$ is precisely the translation by $Le$. This argument uses the prescribed itinerary only, not the shape of the remaining boundary.

Choose a perpendicular unit vector $n$ and coordinates $(X,Y)$ in the basis $(e,n)$, with origin at the reference collision. Represent each nearby outgoing oriented line by
\[
Y=u+X\tan\theta.
\]
Here $u$ is its intersection coordinate with $X=0$, and the direction is $\cos\theta\,e+\sin\theta\,n$. Note that $\theta$ is measured from the reference direction $e$, not from the normal to the boundary; the reference orbit may hit the boundary at any angle, and it corresponds to $(u,\theta)=(0,0)$. The line coordinates are a smooth chart on collision states near $z$: the outgoing line intersects the local reflecting side transversely, so the collision point is uniquely recovered. The unfolded line is unchanged throughout the itinerary. To fold the final copy back to the original one, subtract $Le$. In the new coordinates its equation is $Y=(u+L\tan\theta)+X\tan\theta$, which yields exactly \eqref{eq:shear}.

Regularity and the finite length of the itinerary ensure that every sufficiently close state follows the same sequence of flat sides for $m$ steps. Shrinking the chart if necessary makes all the preceding operations valid.\end{proof}

\begin{remark}
For even $p$ the same argument works with $m=p$. For odd $p$, the one-period unfolding may have a reflection as its linear part, so taking two periods is essential to this uniform formulation; the Fagnano orbit in an acute triangle, of period $3$, is an example. In particular, nearby states with $\theta=0$ return after $2p$ steps; their least period need not be $p$.
\end{remark}

\begin{remark}\label{measure}
In oriented-line coordinates the collision measure is $d\mu=\kappa\cos\theta\,du\,d\theta$ for some $\kappa>0$. Indeed the signed perpendicular distance is $P=u\cos\theta$, and the line measure $dP\,d\theta$ equals $\cos\varphi\,ds\,d\varphi$ up to normalization. The shear preserves both $du\,d\theta$ and $\cos\theta\,du\,d\theta$, since its Jacobian determinant is one and it preserves $\theta$.
\end{remark}
\begin{center}
\begin{minipage}{\linewidth}
\centering
\begin{tikzpicture}[scale=0.87,>=Latex]
\draw[gray,dashed] (0,-.15)--(0,2) node[above]{\small $X=0$};
\draw[gray,dashed] (6,-.15)--(6,2) node[above]{\small $X=L$};
\draw[->,gray] (-.5,0)--(6.8,0) node[right]{$X$};
\draw[line width=2pt,black!45] (0,0)--(6,0);
\node[below=4pt] at (3,0) {\small reference trajectory ($\theta=0$), length $L$};
\fill (0,0) circle(1.6pt);
\draw[very thick,blue!65!black,->] (0,.45)--(6,1.55);
\node[left] at (0,.45) {$u$};\node[right] at (6,1.55) {$u+L\tan\theta$};
\draw[thin] (0,.45)--(2,.45);\draw (1,.45) arc(0:10.4:1);\node at (1.45,.62) {$\theta$};
\end{tikzpicture}
\par\medskip
{\small\justifying Figure 1. Unfolded return in oriented-line coordinates. The reference trajectory has $\theta=0$ by definition of the coordinates and length $L$. The dashed lines are the transversals $X=0$ and $X=L$, not boundary sides, which are not drawn; the nearby line meets them at heights $u$ and $u+L\tan\theta$.\par}
\end{minipage}
\end{center}

\section{Main theorem}
\begin{theorem}\label{main}
Suppose $T$ admits a regular periodic orbit whose collisions all lie in the interiors of locally straight boundary segments. There is $\varepsilon_0>0$ such that for every $\delta>0$ a nonempty open set $U_\delta\subset M$ of positive collision measure consists of initial states of periodic $\delta$-pseudo-orbits not $\varepsilon_0$-shadowed even over one pseudo-period. In particular $T$ fails shadowing. If $M_\infty$ has full collision measure, the same conclusion holds with all pseudo-orbit states in $M_\infty$ for a full-measure subset of $U_\delta$.
\end{theorem}
\begin{proof}
Apply Lemma~\ref{shear} and Proposition~\ref{abstract} with $f(\theta)=L\tan\theta$, choosing a sufficiently small rectangle. Remark~\ref{measure} gives positive measure. For the complete-regularity claim, for fixed $N,j$ the map $(u_0,\theta)\mapsto(u_j,\theta_j)$ is a local diffeomorphism (a shear possibly followed by angle reflection). The preimages of the exceptional null set are null, and the union over $N,j$ is countable. Intermediate iterates of complete regular states remain complete regular.
\end{proof}
The positive measure in Theorem~\ref{main} refers to the set of initial states, each of which admits some specially chosen non-shadowable pseudo-orbit. It does not mean that random errors, such as round-off, produce non-shadowable trajectories with positive probability.
\section{Quantitative refinement and local optimality}\label{quant}
In the preceding construction, a single angle reversal gives angular width of order $\delta$. Turning the angle gradually gives a larger set.
\begin{proposition}\label{lower}
Under the hypotheses of Theorem~\ref{main}, there exist $\varepsilon_0,c_0,\delta_0>0$ such that for $0<\delta<\delta_0$ an open set $U'_\delta$ of measure at least $c_0\sqrt\delta$ consists of initial states of periodic $\delta$-pseudo-orbits not $\varepsilon_0$-shadowed over one pseudo-period. On a subset of comparable measure the period is $O(\delta^{-1/2})$ collisions. If $M_\infty$ has full collision measure, these assertions hold with all pseudo-orbit states in $M_\infty$ after discarding a null set of initial conditions.
\end{proposition}
\begin{proof}
Use the chart of Lemma~\ref{shear} with $R(3a,2b)$ as above, $2b\le1$, and write $t(\theta)=L\tan\theta$. On $[0,1]$, $\theta\le\tan\theta\le2\theta$. Choose $\varepsilon_0$ as in Proposition~\ref{abstract}, with $a/32$ in place of $a/8$. Let $\Lambda$ be a Lipschitz constant of $\Psi^{-1}$ on $R(3a,2b)$. Put
\[
\beta=\min\left\{\sqrt{\frac{a\delta}{4L\Lambda}},\frac{a}{32L},b\right\},\qquad U'_\delta=\Psi^{-1}((-a/4,a/4)\times(0,\beta)).
\]
For small $\delta$, the first term is the minimum, so $\mu(U'_\delta)\ge c_0\sqrt\delta$. Let $(U_0,\theta_0)\in\Psi(U'_\delta)$, $n=\lceil a/(4L\theta_0)\rceil$ and $\sigma=\theta_0/n$. Then $L\theta_0 n\in[a/4,a/4+a/32)$ and $\sigma\le4L\theta_0^2/a<\delta/\Lambda$. Define
\[
\theta_j=\theta_0(1-j/n),\quad \theta_{2n+j}=-\theta_0(1-j/n)\quad(0\le j<2n),\qquad \theta_{4n}=\theta_0,
\]
and $U_{j+1}=U_j+t(\theta_j)$ for $0\le j<4n$. Put $z_j=\Psi^{-1}(U_j,\theta_j)$. The angular errors are $\sigma$, so the metric errors are less than $\delta$.

\emph{Closing.} The angles $\theta_1,\ldots,\theta_{2n-1}$ are symmetric about zero. Hence $U_{2n}=U_0+t(\theta_0)$ and $U_{4n}=U_0$ by oddness of $t$; thus $z_{4n}=z_0$.

\emph{Excursion.} Put $E=U_n-U_0=\sum_{k=1}^n t(k\theta_0/n)$. The bounds on the tangent give
\[a/8\le \tfrac12 L\theta_0(n+1)\le E\le L\theta_0(n+1)<a/2.\]
The sequence increases up to $n$, decreases to $3n$ (with possible equal consecutive values at zero angles), where $U_{3n}=U_0+t(\theta_0)-E$, and increases back to $U_0$. Since $E\ge t(\theta_0)$, all $U_j$ lie in $(-3a/4,3a/4)$, hence all $z_j\in K=\Psi^{-1}(R(a,b))$. This also justifies using the chart and its Lipschitz bound in the construction.

\emph{No shadowing.} Lift to $T$ as in Proposition~\ref{abstract}. If an exact orbit shadows it up to $4nm$, its sampled transverse coordinates must be monotone. However,
\[
 u(y_n)-u(y_0)>E-a/16>0,\qquad
 u(y_{3n})-u(y_n)<t(\theta_0)-2E+a/16<0,
\]
using $t(\theta_0)<a/16$ and $E\ge a/8$. This is impossible. For $\theta_0\in(\beta/2,\beta)$ the period $4nm$ is $O(\delta^{-1/2})$, and the restricted strip has comparable measure.

\emph{Complete regularity.} For fixed $n,j$ with $\theta_j\ne0$, the map $(U_0,\theta_0)\mapsto(U_j,\theta_j)$ has triangular derivative with diagonal entries $1$ and a nonzero constant. It is a local diffeomorphism. At $j=n,3n$, the angle is zero, and the states are regular periodic states by Lemma~\ref{shear}; hence they already belong to $M_\infty$. A countable union of null preimages over the remaining $n,j$ completes the proof.
\end{proof}
\begin{center}
\begin{tikzpicture}[x=0.8cm,y=0.8cm,>=Latex]
\draw[->] (0,0)--(8.7,0) node[right]{$j$};\draw[->] (0,0)--(0,3.6) node[above]{$u_j$};
\fill[blue!10] (0,.65)--(4,2.85)--(8,.65)--(8,1.15)--(4,3.35)--(0,1.15)--cycle;
\draw[thick,blue!65!black] (0,.9)--(4,3.1)--(8,.9);
\foreach \x in {0,1,2,3,4,5,6,7,8}{\pgfmathsetmacro{\yy}{.9+.55*(4-abs(\x-4))}\fill[blue!65!black] (\x,\yy) circle(2pt);}
\draw[dashed] (4,0)--(4,3.1);\node[below] at (0,0){$0$};\node[below] at (4,0){$N$};\node[below] at (8,0){$2N$};
\draw[thick,gray,dashed] (0,1.75)--(8,1.75);
\end{tikzpicture}
\par\small Figure 2. A transverse excursion and its return. No monotone sequence stays in the shaded tolerance band.
\end{center}

\begin{proposition}[Local upper bound]\label{upper}
Let $F(u,\theta)=(u+L\tan\theta,\theta)$, $L>0$, and $K_c=R(a,b)$ with $0<b<\pi/2$. There is $C>0$ such that for every $0<\eta\le1$ the following holds, with pseudo-orbits of $F$ measured in the maximum norm.
\begin{enumerate}
\item[(a)] If $(u_j,\theta_j)_{0\le j\le\ell}$ is an $\eta$-pseudo-orbit segment of $F$ in $K_c$ with $\ell\ge1$ (the number of steps), then
\[|\theta_0|\le C\max\{\sqrt\eta,\ell^{-1}\}.\]
\item[(b)] Any infinite forward $\eta$-pseudo-orbit of $F$ in $K_c$ satisfies $|\theta_j|\le C\sqrt\eta$ at every index.
\end{enumerate}
\end{proposition}
\begin{proof}
The pseudo-orbit inequalities give
\[|\theta_{j+1}-\theta_j|<\eta,\qquad |u_{j+1}-u_j-L\tan\theta_j|<\eta.\]
(a) By symmetry assume $\theta_0>0$; the negative case follows by reflecting both coordinates, and $\theta_0=0$ is immediate. If $\theta_0<\max\{4\eta,4\eta/L\}$, then $\theta_0\le\max\{4,4/L\}\sqrt\eta$ because $\eta\le1$. Otherwise let $N=\lfloor\theta_0/(2\eta)\rfloor$, so that $N\ge\theta_0/(4\eta)$ and $\theta_j\ge\theta_0/2$ for $0\le j<N$. Using $\tan\theta_j\ge\theta_j$ and $\eta\le L\theta_0/4$,
\[u_{j+1}-u_j\ge L\theta_0/2-\eta\ge L\theta_0/4\qquad(0\le j<N).\]
Put $\ell'=\min\{\ell,N\}$ and sum over $0\le j<\ell'$; since $u_0,u_{\ell'}\in[-a,a]$,
\[2a\ge u_{\ell'}-u_0\ge \ell' L\theta_0/4 .\]
If $\ell'=N$, this gives $2a\ge L\theta_0^2/(16\eta)$, hence $\theta_0\le\sqrt{32a/L}\,\sqrt\eta$. If $\ell'=\ell$, it gives $\theta_0\le 8a/(L\ell)$. Thus (a) holds with $C=\max\{\sqrt{32a/L},\,8a/L,\,4,\,4/L\}$.

(b) Every forward tail $(u_{j+k},\theta_{j+k})_{k\ge0}$ contains segments of every length. Letting $\ell\to\infty$ in (a) gives the claimed bound at each index $j$.
\end{proof}
\begin{corollary}[Escape time]\label{escape}
With $C$ as in Proposition~\ref{upper}, let $0<\eta\le1$ and $|\theta_0|>C\sqrt\eta$. Every $\eta$-pseudo-orbit segment of $F$ starting at $(u_0,\theta_0)$ and contained in $K_c$ has at most $C/|\theta_0|$ steps. Hence any continuation leaves $K_c$ by step $\lfloor C/|\theta_0|\rfloor+1$ at the latest.
\end{corollary}
\begin{proof}
For such a segment with $\ell\ge1$ steps, Proposition~\ref{upper}(a) gives $|\theta_0|\le C\max\{\sqrt\eta,\ell^{-1}\}$, and the maximum cannot be $\sqrt\eta$. Hence $|\theta_0|\le C/\ell$.
\end{proof}

\begin{proposition}[Maximal confinement time]\label{asymescape}
For the shear $F$ and rectangle $K_c$ of Proposition~\ref{upper}, let $0<|\theta|\le b$. For $\eta>0$, let $\tau_\eta^{\max}(\theta)\in[0,\infty]$ be the supremum of the numbers of steps $n\ge0$ of $\eta$-pseudo-orbit segments in $K_c$ starting at $(u,\theta)$, with $u\in[-a,a]$ arbitrary. For $\eta=0$ use exact orbits. Then:
\begin{enumerate}
\item[(a)] $\tau_0^{\max}(\theta)=\left\lfloor\dfrac{2a}{L|\tan\theta|}\right\rfloor$.
\item[(b)] If $|\theta|\le\min\{b,1,a/(32L)\}$ and $|\theta|<\sqrt{a\eta/(4L)}$, then $\tau_\eta^{\max}(\theta)=\infty$.
\item[(c)] As $\theta\to0$ and $\eta/\theta^2\to0$ with $\eta>0$,
\[\frac{\tau_\eta^{\max}(\theta)}{\tau_0^{\max}(\theta)}\longrightarrow 1.\]
\end{enumerate}
\end{proposition}
\begin{proof}
By symmetry take $\theta>0$.

(a) Exact trajectories have $u_j=u_0+jL\tan\theta$, and the longest segment starts at $u_0=-a$.

(b) Run the construction in the proof of Proposition~\ref{lower} directly for $F$, with $\theta_0=\theta$ and any $U_0\in(-a/4,a/4)$. With $n=\lceil a/(4L\theta)\rceil$ and $\sigma=\theta/n$, the sequence $(U_j,\theta_j)$ satisfies $U_{j+1}=U_j+L\tan\theta_j$ exactly, and consecutive angles differ by $\sigma\le4L\theta^2/a<\eta$. Hence it is an $\eta$-pseudo-orbit of $F$ in the maximum norm. The closing and excursion estimates there use only $\theta\le\min\{1,a/(32L)\}$; they show that the sequence is periodic and stays in $(-3a/4,3a/4)\times[-\theta,\theta]\subset K_c$. Its periodic extension is an infinite $\eta$-pseudo-orbit in $K_c$ starting at $(U_0,\theta)$.

(c) Every exact segment is an $\eta$-pseudo-orbit, so $\tau_\eta^{\max}\ge\tau_0^{\max}$. For sufficiently small parameters in the stated regime, $\eta\le1$ and $\theta>C\sqrt\eta$, with $C$ from Proposition~\ref{upper}. By Corollary~\ref{escape}, every admissible segment has $n\le C/\theta$. The pseudo-orbit inequalities imply $|\theta_j-\theta|\le j\eta$. With $A=\sec^2 b$, the mean value theorem gives $|\tan\theta_j-\tan\theta|\le Aj\eta$. Consequently,
\[
\left|u_n-u_0-nL\tan\theta\right|
\le n\eta+\tfrac12 LA\eta n(n-1)
\le C_4\eta n^2\qquad(n\ge1),
\]
where $C_4=1+LA/2$. The estimate also holds for $n=0$. Since $n\le C/\theta$ and $u_n-u_0\le2a$, we obtain the uniform bound
\[nL\tan\theta\le 2a+C_4C^2\eta/\theta^2.\]
Taking the supremum over segments and using $\tau_0^{\max}(\theta)\sim 2a/(L\theta)$ as $\theta\to0$ proves the limit by squeezing.
\end{proof}
\begin{remark}
Parts (b) and (c) give a dichotomy at the angular scale $\sqrt\eta$. Below $c\sqrt\eta$, with $c=\sqrt{a/(4L)}$, small errors can keep a pseudo-orbit in $K_c$ forever by reversing its drift. If $\theta/\sqrt\eta\to\infty$, bounded errors do not change the maximal confinement time to first order. The comparison concerns maximal numbers of confined steps, not individual escape times from the same initial position. These are confinement estimates, not lower bounds on the time needed to detect failure of shadowing.
\end{remark}

We now transfer Proposition~\ref{upper} and its consequences to pseudo-orbits of $T$. Fix the chart $\Psi$ of Lemma~\ref{shear}, the constants $a,b$ of Proposition~\ref{lower}, and $K=\Psi^{-1}(R(a,b))$.

\begin{definition}[Confinement]\label{confine}
Write $K_r=T^rK$ for $0\le r<m$. Choose compact regular neighborhoods $H_r$ of $K_r$ inside the corresponding smooth branch domains, small enough that all the finitely many relevant iterates are defined and smooth on neighborhoods of these sets, and set $H_0=K$. This is possible after shrinking the chart, by regularity of the reference itinerary. A finite or infinite sequence $(x_k)$ is \emph{confined to the itinerary} if $x_{jm+r}\in H_r$ for every $j\ge0$ and $0\le r<m$ for which the index is defined.
\end{definition}

The pseudo-orbits of Propositions~\ref{abstract} and~\ref{lower} are confined, since their intermediate iterates belong to $K_r$.

\begin{lemma}[Reduction to the return map]\label{reduce}
There are $C_2,\delta_1>0$ such that, if $(x_k)$ is a confined $\delta$-pseudo-orbit of $T$ with $\delta<\delta_1$, then the sampled sequence $(\Psi(x_{jm}))_j$ is a $C_2\delta$-pseudo-orbit of $F=T^m$ in $R(a,b)$ in the maximum norm, of length equal to the number of complete returns.
\end{lemma}
\begin{proof}
On these neighborhoods, $T$ has uniform local Lipschitz bounds for sufficiently close pairs, by smoothness in local collision coordinates. Let $B\ge1$ be a common bound. Comparing $x_{jm+r}$ with $T^rx_{jm}$ inductively gives a distance at most $\delta(1+B+\cdots+B^{r-1})$: the comparison starts at zero, all exact intermediate states lie in $K_r$, and for $\delta$ small the accumulated errors keep the comparison inside the regular neighborhoods. Thus $d(T^mx_{jm},x_{(j+1)m})\le C_1\delta$. Both points lie in the larger chart, where $\Psi$ has a uniform local Lipschitz bound, and $\Psi(T^mx_{jm})=F(\Psi(x_{jm}))$ by Lemma~\ref{shear}. Since $x_{jm}\in H_0=K$, the sampled points lie in $R(a,b)$.
\end{proof}

\begin{corollary}[Sharp local measure scale]\label{sharp}
With the confinement of Definition~\ref{confine}, the outer collision measure of initial states in $K=\Psi^{-1}(R(a,b))$ admitting infinite forward $\delta$-pseudo-orbits confined to this itinerary is $\asymp\sqrt\delta$ as $\delta\downarrow0$. The same two-sided bound holds for the subset admitting periodic pseudo-orbits that are not $\varepsilon_0$-shadowed, with $\varepsilon_0$ fixed as in Proposition~\ref{lower}.
\end{corollary}
\begin{proof}
By Lemma~\ref{reduce} and Proposition~\ref{upper}, every initial state in question satisfies $|\theta_0|\le C_3\sqrt\delta$ for $\delta$ small. Remark~\ref{measure} bounds the outer collision measure of the containing strip by $4\kappa a C_3\sqrt\delta$. The lower bound, also for periodic non-shadowable pseudo-orbits, follows from the open set $U'_\delta$ of Proposition~\ref{lower}. Outer measure avoids any measurability assumption on the existentially defined sets.
\end{proof}
\begin{corollary}[Finite-time bound for the billiard map]\label{finite}
Let $C_*=C\max\{1,\sqrt{C_2}\}$, with $C$ from Proposition~\ref{upper} and $C_2$ from Lemma~\ref{reduce}. For $\delta>0$ sufficiently small, every confined $\delta$-pseudo-orbit of $T$ with $\ell\ge1$ complete returns satisfies
\[
 |\theta_0|\le C_*\max\{\sqrt\delta,\ell^{-1}\}.
\]
In particular, if $|\theta_0|>C_*\sqrt\delta$, then $\ell\le C_*/|\theta_0|$, and any continuation violates confinement by collision index $m(\lfloor C_*/|\theta_0|\rfloor+1)$ at the latest, if it is defined that far.
\end{corollary}
\begin{proof}
By Lemma~\ref{reduce}, the sampled sequence is a $C_2\delta$-pseudo-orbit of $F$ in $R(a,b)$ with $\ell$ steps, and $C_2\delta\le1$ for small $\delta$. Proposition~\ref{upper}(a) gives $|\theta_0|\le C\max\{\sqrt{C_2\delta},\ell^{-1}\}\le C_*\max\{\sqrt\delta,\ell^{-1}\}$. The second assertion follows as in Corollary~\ref{escape}.
\end{proof}

\begin{corollary}[Maximal confinement time for the billiard map]\label{billiardconf}
For $0<|\theta|\le b$ and $\delta>0$, let $\tau_\delta^{T}(\theta)\in[0,\infty]$ be the supremum of the numbers $\ell$ of complete returns of confined $\delta$-pseudo-orbits of $T$ whose initial state $x_0\in K$ has $\theta(x_0)=\theta$. Then $\tau_\delta^{T}(\theta)/\tau_0^{\max}(\theta)\to1$ as $\theta\to0$ and $\delta/\theta^2\to0$, with $\tau_0^{\max}$ as in Proposition~\ref{asymescape}.
\end{corollary}
\begin{proof}
For the lower bound, take $x_0=\Psi^{-1}(-a\,\mathrm{sgn}\,\theta,\theta)$. By Lemma~\ref{shear}, its exact orbit has $T^{jm}x_0=\Psi^{-1}(F^j\Psi(x_0))\in K$ for $0\le j\le\tau_0^{\max}(\theta)$, and its intermediate iterates lie in $K_r\subset H_r$. Thus the finite exact orbit up to index $m\tau_0^{\max}(\theta)$ is a confined $\delta$-pseudo-orbit with $\tau_0^{\max}(\theta)$ complete returns. For the upper bound, if $\delta<\delta_1$, Lemma~\ref{reduce} turns a confined $\delta$-pseudo-orbit with $\ell$ complete returns into a $C_2\delta$-pseudo-orbit segment of $F$ in $R(a,b)$ with $\ell$ steps, starting at angle $\theta$. Hence $\ell\le\tau_{C_2\delta}^{\max}(\theta)$. Since $C_2\delta/\theta^2\to0$, Proposition~\ref{asymescape}(c) gives the claim.
\end{proof}

\begin{remark}
The upper bound in Corollary~\ref{sharp} applies even to shadowable or nonperiodic infinite pseudo-orbits, and controls every sampled angle. In Corollary~\ref{finite} the transition between the two terms occurs at $\ell\asymp\delta^{-1/2}$, the same order as the period on the restricted strip in Proposition~\ref{lower}. Shorter segments are controlled by the reciprocal-length term, which may be weaker than the chart bound $b$. These estimates are local to the specified itinerary: they neither establish a global upper bound nor a lower bound on the time needed to detect non-shadowability.
\end{remark}
\section{Applications}\label{apps}
\begin{corollary}
A planar billiard with two parallel flat boundary segments admitting a regular perpendicular two-bounce trajectory fails shadowing. This includes every Bunimovich stadium and elliptical stadium \cite{canale} with straight sides of positive length, and mushroom billiards with a rectangular stem \cite{mushroom}.
\end{corollary}
\begin{proof}
The perpendicular trajectory satisfies Theorem~\ref{main}. The sides need not have equal length; only a nondegenerate regular perpendicular corridor is required. The parallel segments in the stadiums and rectangular stems supply such a corridor.
\end{proof}
\begin{corollary}
Every polygonal billiard admitting a regular periodic orbit fails shadowing. This includes rational polygons, acute triangles (via the Fagnano orbit), right triangles \cite{cipra,troubet}, and obtuse triangles with largest angle at most $100^\circ$ \cite{schwartz}; a computer-assisted extension to $112.3^\circ$ is reported in \cite{tokarsky}.
\end{corollary}
\begin{proof}
All regular collisions in a polygon are flat. Rational polygons admit periodic cylinders \cite{masur}; the other cases follow from the cited periodic-orbit results. Apply Theorem~\ref{main}.
\end{proof}
The theorem also applies to mixed curved and flat boundaries with no pair of parallel sides, provided a regular periodic orbit is supported entirely on flat pieces. No existence theorem for periodic trajectories in arbitrary polygons is needed.
\section{Extension to higher-dimensional billiards}\label{sec:higher-dim}

The planar argument does not depend on the dimension of the table. What it needs is an exact normal form for the return map near a periodic orbit reflecting only on flat pieces of the boundary. In dimension at least three one new phenomenon appears: the return map is a shear followed by a rotation around the periodic orbit, possibly of infinite order. We show that the obstruction persists. To avoid a clash with the metric $d$, we write $\nu$ for the dimension.

\subsection{Setting}

Let $Q\subset\mathbb R^\nu$, $\nu\ge2$, be a bounded billiard table whose boundary consists of finitely many smooth $(\nu-1)$-dimensional pieces. Collision states, the metric $d$, the collision map $T$, its domain $D_T$, the set $M_\infty$ and the notions of pseudo-orbit and shadowing are defined exactly as in Section~2. The invariant collision measure has a smooth positive density in local coordinates near any regular collision state.

A periodic orbit $\gamma$ with $p$ collisions is regular if all its collisions are transverse, take place in the interiors of smooth pieces, and $\gamma$ has no other contact with the boundary. We assume that each piece hit by $\gamma$ is flat near the collision point, that is, contained in an affine hyperplane $H_{i_k}$, $k=1,\dots,p$. Let $z=(x_0,v_0)$ be a state of $\gamma$, put $E=v_0^\perp\subset\mathbb R^\nu$, and let $L>0$ be the length of $\gamma$ over $p$ collisions.

\subsection{Twisted normal form}

Unfold the sequence of $p$ collisions of $\gamma$ as in Lemma~\ref{shear}, and let $g$ be the isometry of $\mathbb R^\nu$ taking the original table to the final copy, with linear part $G\in O(\nu)$. Since $z$ returns to itself, $g(x_0)=x_0+Lv_0$ and $Gv_0=v_0$. Hence $G$ preserves $E$, and
\[
  B=G^{-1}|_E\in O(E).
\]
Equivalently, $G^{-1}=S_{i_p}\cdots S_{i_1}$, where $S_i=I-2n_in_i^{\top}$ is the linear reflection in $H_i$ and $n_i$ is a unit normal to $H_i$; it maps the initial velocity of an orbit to its velocity after $p$ collisions.

\begin{lemma}[Twisted normal form]\label{lem:twisted}
There is a smooth chart $\Psi$ from a neighborhood of $z$ in $M$ onto a neighborhood of $(0,0)$ in $E\times E$, with $\Psi(z)=(0,0)$, in which the local branch of $T^p$ is
\begin{equation}\label{eq:twisted}
  F(u,\xi)=\bigl(B(u+L\xi),\,B\xi\bigr).
\end{equation}
\end{lemma}

\begin{proof}
Represent each outgoing oriented line near the reference one by
\[
  \{x_0+u+s(v_0+\xi):\ s\in\mathbb R\},\qquad u,\xi\in E .
\]
As in Lemma~\ref{shear}, these line coordinates are a smooth chart on collision states near $z$: the line meets the local flat face transversally, so the collision point is recovered. Regularity and the finite length of the itinerary ensure that every nearby state follows the same sequence of flat faces for $p$ steps, and the unfolded line does not change. Since $g(x_0+y)=x_0+Lv_0+Gy$ and $GE=E$, the final copy of the transversal $x_0+E$ is $x_0+Lv_0+E$, which the unfolded line meets at $x_0+Lv_0+u+L\xi$. Folding back by $g^{-1}$, the outgoing line after $p$ collisions passes through $x_0+G^{-1}(u+L\xi)$ with direction $G^{-1}(v_0+\xi)=v_0+G^{-1}\xi$. Its coordinates are therefore $(B(u+L\xi),B\xi)$.
\end{proof}

For $\nu=2$, $E$ is a line, $\xi=\tan\theta$, and $B=\pm1$. When $B=1$, \eqref{eq:twisted} is the shear of Lemma~\ref{shear} with $m=p$; when $B=-1$ (for instance for an odd period, Remark~4), it is a shear composed with the reflection $(u,\xi)\mapsto(-u,-\xi)$.

\subsection{The obstruction}

For $\alpha,\beta>0$ write $R_E(\alpha,\beta)=\{(u,\xi)\in E\times E:\ |u|\le\alpha,\ |\xi|\le\beta\}$, with $|\cdot|$ the Euclidean norm.

\begin{proposition}\label{prop:twisted}
Let $(X,d)$ be a metric space and $T:D\to X$, $D\subset X$. Let $E$ be a Euclidean space of positive dimension and $B\in O(E)$. Suppose there exist $m\ge1$, $L,a,b>0$ with $2Lb\le a$, an open set $W\subset X$, and a homeomorphism $\Psi:W\to V$ onto an open set $V\subset E\times E$ with $R_E(3a,2b)\subset V$, such that $T^m$ is defined throughout $\Psi^{-1}(R_E(2a,2b))$ and
\[
  \Psi T^m\Psi^{-1}(u,\xi)=\bigl(B(u+L\xi),\,B\xi\bigr).
\]
Then there exists $\varepsilon_0>0$ such that for every $\delta>0$ there is $\beta\in(0,b)$ for which every point of
\[
  U_\delta=\Psi^{-1}\bigl(\{(u,\xi):\ |u|<a/4,\ 0<|\xi|<\beta\}\bigr)
\]
starts an infinite $\delta$-pseudo-orbit that is not $\varepsilon_0$-shadowed, not even over a finite initial segment. If $B^s=I$ for some $s\ge1$, the pseudo-orbit can be taken periodic. In particular, $T$ does not have the shadowing property.
\end{proposition}

\begin{proof}
Put $F=T^m$, $K=\Psi^{-1}(R_E(a,b))$, and write $\Psi(y)=(u(y),\xi(y))$ for $y\in W$. As in Proposition~\ref{abstract}, by compactness and uniform continuity choose $\varepsilon_0>0$ such that if $x\in K$ and $d(x,y)<\varepsilon_0$, then $y\in\Psi^{-1}(R_E(2a,2b))$ and $|u(y)-u(x)|<a/8$. Given $\delta>0$, choose $\eta\in(0,b)$ such that $d(\Psi^{-1}(u,\xi),\Psi^{-1}(u,-\xi))<\delta$ for $|u|\le a$ and $|\xi|<\eta$, and then $0<\beta<\eta$ with $L\beta<a/8$.

\emph{Rotating frame.} The key observation is that the rotation can be removed by a time-dependent change of coordinates. If $(u_j,\xi_j)=F^j(u_0,\xi_0)$ for an exact orbit, then
\begin{equation}\label{eq:frame}
  B^{-j}u_j=u_0+jL\xi_0,\qquad B^{-j}\xi_j=\xi_0 ,
\end{equation}
by induction on $j$. In the frame $(q,\zeta)=(B^{-j}u,B^{-j}\xi)$ at time $j$, exact orbits are orbits of the untwisted shear $S(q,\zeta)=(q+L\zeta,\zeta)$, and $B$ preserves all distances in $E$.

\emph{Construction.} Let $(u_0,\xi_0)\in\Psi(U_\delta)$, put $e=\xi_0/|\xi_0|$, $h=L|\xi_0|\in(0,a/8)$ and $N=\lceil a/(2h)\rceil$, so that $a/2\le Nh<5a/8$. Define $(q_j,\zeta_j)$ for $0\le j\le 2N$ by
\[
  (q_j,\zeta_j)=\begin{cases}
  (u_0+jhe,\ \xi_0), & 0\le j<N,\\
  (u_0+(2N-j)he,\ -\xi_0), & N\le j<2N,\\
  (u_0,\ \xi_0), & j=2N,
  \end{cases}
\]
extend it with period $2N$ in $j$, and set $z_j=\Psi^{-1}(B^jq_j,B^j\zeta_j)$ for $j\ge0$. All $z_j$ lie in $K$, since $|B^jq_j|=|q_j|<a/4+5a/8$ and $|B^j\zeta_j|=|\xi_0|<\beta$. By \eqref{eq:twisted}, $Fz_j=\Psi^{-1}\bigl(B^{j+1}(q_j+L\zeta_j),B^{j+1}\zeta_j\bigr)$. Since $L\xi_0=he$, we have $S(q_j,\zeta_j)=(q_{j+1},\zeta_{j+1})$ except when $j\equiv N-1$ or $2N-1 \pmod{2N}$, where $S(q_j,\zeta_j)=(q_{j+1},-\zeta_{j+1})$. Hence $Fz_j=z_{j+1}$ except at those indices, where $Fz_j$ and $z_{j+1}$ are of the form $\Psi^{-1}(u,-\xi)$ and $\Psi^{-1}(u,\xi)$ with $|u|\le a$ and $|\xi|<\eta$, so that $d(Fz_j,z_{j+1})<\delta$. As in Proposition~\ref{abstract}, $x_{jm+r}=T^rz_j$ ($j\ge0$, $0\le r<m$) is an infinite $\delta$-pseudo-orbit of $T$. If $B^s=I$, then $z_{j+2Ns}=z_j$ and the pseudo-orbit is periodic.

\emph{No shadowing.} Suppose $d(T^ky,x_k)<\varepsilon_0$ for $0\le k\le 2Nm$, and let $y_j=T^{jm}y$. Each $y_j$ lies in $\Psi^{-1}(R_E(2a,2b))$, so the normal form applies along the sampled orbit and \eqref{eq:frame} gives $B^{-j}u(y_j)=u(y_0)+jL\xi(y_0)$. Hence the scalar sequence $s_j=\langle B^{-j}u(y_j),e\rangle$ is affine in $j$, and in particular monotone. On the other hand, since $B$ is an isometry, $|B^{-j}u(y_j)-q_j|=|u(y_j)-u(z_j)|<a/8$, and therefore $|s_j-\langle q_j,e\rangle|<a/8$. As $\langle q_N-q_0,e\rangle=\langle q_N-q_{2N},e\rangle=Nh\ge a/2$, both $s_N-s_0$ and $s_N-s_{2N}$ exceed $Nh-a/4>0$, which contradicts monotonicity.
\end{proof}

\begin{theorem}\label{thm:higher-dim}
Let $Q\subset\mathbb R^\nu$, $\nu\ge2$, and let $\gamma$ be a regular periodic orbit of $T$ whose collisions all lie in the interiors of flat pieces of the boundary. Then there is $\varepsilon_0>0$ such that for every $\delta>0$ a nonempty open set $U_\delta\subset M$ of positive collision measure consists of initial states of $\delta$-pseudo-orbits that are not $\varepsilon_0$-shadowed, not even over a finite initial segment. In particular $T$ fails shadowing. If the rotation $B$ of $\gamma$ has finite order, the pseudo-orbits can be taken periodic. If $M_\infty$ has full collision measure, all pseudo-orbit states can be taken in $M_\infty$ for a full-measure subset of $U_\delta$.
\end{theorem}

\begin{proof}
By Lemma~\ref{lem:twisted}, after shrinking the chart, the hypotheses of Proposition~\ref{prop:twisted} hold with $m=p$ and $a,b$ small with $2Lb\le a$. The set $U_\delta$ is a nonempty open subset of a regular chart, where the collision measure has a positive density. For the last claim, fix $N$ and $j$: the map $(u_0,\xi_0)\mapsto(B^jq_j,B^j\zeta_j)$ is linear and invertible, so preimages of null sets are null, and the union over $N,j$ is countable, as in Theorem~\ref{main}.
\end{proof}

\begin{remark}[Rotation around the periodic orbit]
For $\nu\ge3$ the rotation $B\in O(\nu-1)$ may be nontrivial, even of infinite order. Then the neighbors of $\gamma$ parallel to it ($\xi=0$) are not periodic: their returns satisfy $u\mapsto Bu$, so they wind around $\gamma$ without closing up. The rotating frame of Proposition~\ref{prop:twisted} is what makes the planar argument work in this case. If $B^s=I$, then $F^s(u,\xi)=(u+sL\xi,\xi)$ is an untwisted shear, the analogue of passing from $p$ to $2p$ collisions in Lemma~\ref{shear}.
\end{remark}

\begin{remark}[Quantitative estimates]
The constructions and bounds of Section~\ref{quant} can be carried out in the rotating frame along the direction $e$, and one expects the set of bad initial states to have measure of order $\delta^{(\nu-1)/2}$, since the angular variable $\xi$ now ranges over a $(\nu-1)$-dimensional space. We do not pursue the details here.
\end{remark}

Examples include tables in $\mathbb R^\nu$ with two parallel flat faces carrying a regular perpendicular two-bounce orbit, and polyhedral tables admitting a regular periodic orbit.

\section{Discussion}
The obstruction is local: the pseudo-orbits can be built in arbitrarily small neighborhoods of the periodic itinerary, with the shadowing tolerance chosen accordingly. The mechanism is a shear and reversal of transverse drift, not a discontinuity. The sharp measure scale in Corollary~\ref{sharp} concerns infinite pseudo-orbits confined to the prescribed itinerary. The finite-time estimates in Corollaries~\ref{escape} and~\ref{finite} quantify how long approximate trajectories can stay in the itinerary when their initial angle exceeds the $\sqrt\delta$ scale. Proposition~\ref{asymescape} and Corollary~\ref{billiardconf} further show a dichotomy at the angular scale $\sqrt\delta$: below it, confinement can last forever; well above it, the maximal confinement time is asymptotically the exact one. The result concerns worst-case bounded deterministic errors, and does not imply positive probability under a particular stochastic or floating-point error model.

Further questions include whether a corresponding global estimate is possible for pseudo-orbits leaving the neighborhood, whether analogous obstructions arise near periodic trajectories with curved reflections, whether the quantitative estimates of Section~\ref{quant} hold in higher dimensions with the scale $\delta^{(\nu-1)/2}$, and whether the construction rules out weaker notions such as average or limit shadowing.


\begin{thebibliography}{16}
\bibitem{bessa} M. Bessa, J. Lopes Dias and M. J. Torres, On shadowing and hyperbolicity for geodesic flows on surfaces, \emph{Nonlinear Anal.} \textbf{155} (2017), 250--263. doi:10.1016/j.na.2017.02.006.
\bibitem{bunimovich} L. A. Bunimovich, On the ergodic properties of nowhere dispersing billiards, \emph{Commun. Math. Phys.} \textbf{65} (1979), 295--312.
\bibitem{mushroom} L. A. Bunimovich, Mushrooms and other billiards with divided phase space, \emph{Chaos} \textbf{11} (2001), no.~4, 802--808. doi:10.1063/1.1418763.
\bibitem{canale} E. Canale, R. Markarian, S. Oliffson Kamphorst and S. Pinto de Carvalho, A lower bound for chaos on the elliptical stadium, \emph{Physica D} \textbf{115} (1998), 189--202. doi:10.1016/S0167-2789(97)00232-7.
\bibitem{chernov} N. Chernov and R. Markarian, \emph{Chaotic Billiards}, Mathematical Surveys and Monographs 127, AMS, 2006.
\bibitem{cipra} B. Cipra, R. M. Hanson and A. Kolan, Periodic trajectories in right-triangle billiards, \emph{Phys. Rev. E} \textbf{52} (1995), 2066--2071. doi:10.1103/PhysRevE.52.2066.
\bibitem{markarian} R. Markarian, Billiards with polynomial decay of correlations, \emph{Ergodic Theory Dynam. Systems} \textbf{24} (2004), no.~1, 177--197. doi:10.1017/S0143385703000270.
\bibitem{masur} H. Masur and S. Tabachnikov, Rational billiards and flat structures, in \emph{Handbook of Dynamical Systems}, Vol. 1A, Elsevier, 2002, 1015--1089. doi:10.1016/S1874-575X(02)80015-7.
\bibitem{pilyugin} S. Yu. Pilyugin, \emph{Shadowing in Dynamical Systems}, LNM 1706, Springer, 1999. doi:10.1007/BFb0093184.
\bibitem{tikhomirov} S. Yu. Pilyugin and S. Tikhomirov, Lipschitz shadowing implies structural stability, \emph{Nonlinearity} \textbf{23} (2010), no. 10. doi:10.1088/0951-7715/23/10/009.
\bibitem{sakai} S. Yu. Pilyugin and K. Sakai, \emph{Shadowing and Hyperbolicity}, LNM 2193, Springer, 2017. doi:10.1007/978-3-319-65184-2.
\bibitem{bura} A. Bura, C. Good and T. Samuel, The shadowing property for piecewise monotone interval maps, \emph{Amer. Math. Monthly}, to appear; arXiv:2502.05058, 2025.
\bibitem{schwartz} R. E. Schwartz, Obtuse triangular billiards II: one hundred degrees worth of periodic trajectories, \emph{Experiment. Math.} \textbf{18} (2009), no.~2, 137--171.
\bibitem{tokarsky} G. Tokarsky, J. Garber, B. Marinov and K. Moore, One hundred and twelve point three degree theorem, arXiv:1808.06667, 2018.
\bibitem{troubet} S. Troubetzkoy, Periodic billiard orbits in right triangles, \emph{Ann. Inst. Fourier} \textbf{55} (2005), 29--46. doi:10.5802/aif.2088.
\end{thebibliography}
\end{document}